\documentclass[11pt,reqno]{amsart}

\usepackage[utf8]{inputenc}
\usepackage[T1]{fontenc}
\usepackage{newunicodechar}
\newunicodechar{–}{\textendash}
\usepackage{amsmath,amssymb,amsthm}
\usepackage{enumitem}
\usepackage{booktabs}
\usepackage{seqsplit}
\usepackage[a4paper,margin=2.6cm]{geometry}
\usepackage[colorlinks=true,linkcolor=blue,citecolor=blue,urlcolor=blue]{hyperref}

\theoremstyle{plain}
\newtheorem{theorem}{Theorem}
\newtheorem{proposition}[theorem]{Proposition}

\newtheorem{corollary}[theorem]{Corollary}
\theoremstyle{remark}
\newtheorem{remark}[theorem]{Remark}

\newcommand{\st}{\tilde\sigma}
\newcommand{\w}[1]{\texttt{\seqsplit{#1}}}
\begin{document}
\sloppy

\title{Positive braid knots on and below the line $-\sigma = b_1/2$}

\author{Werner Alois Stanggassinger}
\address{Wasserburg am Inn, Bavaria, Germany}
\email{stanggassinger@stainlesssteel4u.de}

\thanks{This work was developed in collaboration with the AI system Claude Code (Anthropic):
the choice of problem, the direction of the work and the computing hardware are due to the author
(a sculptor); the formalisation, the algorithms and the computations were developed by Claude Code
(Anthropic) working with the author. The braid words of Section~\ref{sec:words} were found by another AI system,
Claude in a web browser (model Claude Fable~5.2, Anthropic), in an outside reading round of our project. The collaboration
is stated as a fact, not a disclaimer; details are in the section on tool use at the end.}

\subjclass[2020]{Primary 57K10}
\keywords{positive braid, signature, first Betti number, homogenization, Feller's conjecture}

\date{Zenodo version 2, 24 November 2026 (Zenodo version 1: 14 November 2026). Not refereed.}

\begin{abstract}
Feller conjectured that the closure of every non-trivial positive braid $\beta$ satisfies $-\sigma(\beta) > \tfrac12 b_1(\beta)$, and that the
homogenized signature satisfies $-\st(\beta)\ge\tfrac12 l(\beta)$; both are known for braids on at most four strands. We give seven positive braid
words on five and six strands whose closures are hyperbolic knots with $-\sigma = b_1/2$ (two words) and $-\sigma < b_1/2$ (five words), with exact
signatures. Using the quasi-morphism bound $|\sigma-\st|\le b-1$ and exact signatures of powers, the homogenized inequality also fails, for two of
the words with signatures of powers computed exactly by more than one route and for all seven with signatures of higher powers computed by SnapPy. Powers of one
of the words give knots on five strands arbitrarily far below the line. An exhaustive search among positive $5$-braid knots (floating-point signatures; not a
proof) finds nothing below the line up to word length $22$ and one non-trivial knot on the line at length~$20$. We are not aware of a published example of this kind. All words, and the scripts and logs of our computations, are in the
accompanying deposit, apart from some working records of the searches, some of which its README lists.
\end{abstract}

\maketitle

\section{Feller's conjectures}

For a braid $\beta$ on $b$ strands, $\sigma(\beta)$ denotes the signature of the closure of $\beta$ and $b_1(\beta)$ the smallest first Betti number of a Seifert surface for it (as in~\cite{F1}), and $l(\beta)$
the length of a positive word for $\beta$~\cite[p.~1]{F1}. We use Feller's sign convention, in which positive braids have negative signature; in particular
$\sigma(\sigma_1^n)=-n+1$~\cite[p.~7]{F1}, so $\sigma(T(2,3))=-2$. For a positive braid word in which every generator occurs, Bennequin's formula gives
$b_1(\beta)=l(\beta)-b+1$~\cite[eq.~(1), p.~2]{F1}; such closures are fibred~\cite{Sta}, and the fibre surface is the unique minimal Seifert
surface~\cite[p.~5]{F1}. We call $-\sigma(\beta)-\tfrac12 b_1(\beta)$ the \emph{excess} of $\beta$.

Feller~\cite[p.~1]{F1} states: ``Conjecture. For all non-trivial positive braids $\beta$, the signature is linearly bounded as follows
$b_1(\beta)\ge-\sigma(\beta)>\tfrac12 b_1(\beta)$.'' (Non-trivial means that the closure is not an unlink.) The signature is a quasi-morphism of defect
$b-1$ on the braid group on $b$ strands~\cite[p.~2]{F1}, citing~\cite[Proposition~5.1]{GG}, so the homogenization $\st(\beta)=\lim_{i\to\infty}\sigma(\beta^i)/i$
exists, and~\cite[p.~2]{F1}: ``the above conjecture implies the following homogenized analog. Conjecture. For all positive braids $\beta$, the
homogenization of the signature is linearly bounded as follows $l(\beta)\ge-\st(\beta)\ge\tfrac12 l(\beta)$.''

\emph{Known cases.} For $b=2$ the closure is $T(2,l)$ and $-\sigma=b_1$~\cite[p.~3]{F1}. For $b=3$ the strict inequality is Stoimenow's
Theorem~4.1~\cite[p.~5188]{St}, stated for positive non-split 3-braids other than $\sigma_1\sigma_2$, $\sigma_2\sigma_1$ (in his convention $\sigma>0$ for positive braids); an independent proof by Uchida is reported there~\cite[Remark~4.2]{St}. For $b=4$
it is Feller's Theorem~1~\cite{F2}: for a positive 4-braid whose closure is not an unlink, $-\sigma(\beta)>b_1(\beta)/2$. Since the strict form implies the
homogenized form~\cite[p.~2]{F1}, both hold for $b\le4$. The best general bound we know of is Greene--Liechti's $\sigma\ge b_1/4+\tfrac12$ for positive
braid closures that are not unlinks (their convention, $\sigma\ge0$)~\cite[Theorem~1]{GL}, ``one-half of the optimal bound conjectured by Feller''~\cite[Abstract]{GL};
their \S5 (version~2, 12 December 2025) still treats Feller's statement as a conjecture.

\section{Seven words}\label{sec:words}

Words are written as digit strings, the digit $i$ standing for the positive generator $\sigma_i$.

\begin{center}
\begin{tabular}{@{}lrrrrrrr@{}}
\toprule
name & strands $b$ & length $l$ & $b_1$ & $-\sigma$ & excess & $\det$ & volume \\
\midrule
$\gamma_4$ & 5 & 36 & 32 & 16 & $0$ & 1 & 20.6157 \\
E29 & 6 & 29 & 24 & 12 & $0$ & 5 & 30.8844 \\
K47 & 6 & 47 & 42 & 20 & $-1$ & 17 & 56.9445 \\
K54 & 5 & 54 & 50 & 24 & $-1$ & 1 & 47.9109 \\
K58 & 5 & 58 & 54 & 26 & $-1$ & 11 & 50.2923 \\
K73 & 6 & 73 & 68 & 32 & $-2$ & 77 & 82.4959 \\
K88 & 5 & 88 & 84 & 40 & $-2$ & 13 & 85.5602 \\
\bottomrule
\end{tabular}
\end{center}

\begin{itemize}[leftmargin=2.6em,itemsep=1pt]
\item[$\gamma_4$] \w{243324332433243324132213221322132213}
\item[E29] \w{25132213445342334233423544312}
\item[K47] \w{22513445322134233423342131522134233243342534143}
\item[K54] \w{322341233423342311221322312234123342334233243122312231}
\item[K58] \w{3223412334233423312231223122312234123342334233423122312231}
\item[K73] \w{1422534123342332433452334123324332433243541445342334233442315445344233423}
\item[K88] \w{2433214322132234431223412313423342332431123342312213221324143342332413122312231223124334}
\end{itemize}

\begin{proposition}\label{prop:rows}
For each of the seven words, the closure is a knot, every generator occurs, $b_1=l-b+1$, and $-\sigma$ and $\det$ are as in the table. The closures are
hyperbolic.
\end{proposition}

\begin{proof}[Computation]
The permutation of each word is a single $b$-cycle, so the closure is a knot; $b_1=l-b+1$ by Bennequin's formula. The signature was computed in three
ways, each exactly (R2 and R3 appear to be one form in two implementations, see below, and we count them as one route, so these are two independent routes): (R1) SnapPy's \texttt{Link.signature()}~\cite{SP}, which forms the Goeritz matrix of a checkerboard
surface with the Gordon--Litherland correction~\cite{GoL} and evaluates the quadratic form over $\mathbb{Q}$; (R2) the Seifert matrix $V$ of the closure
from Sage~\cite{Sage}, signature of $V+V^{\mathsf T}$ from its exact integer characteristic polynomial (real-rooted) by Descartes' rule; (R3) the
symmetrized form $S$ of the canonical fibre surface read off the word, evaluated in the same exact way. For R3 the basis has one cycle $c=(i,a,b)$ for each
pair of consecutive occurrences $a<b$ of the generator $\sigma_i$ in the word, ordered by $i$ and then by $a$; $S(c,c)=-2$; $S(c,c')=1$ if $c,c'$ belong to the
same generator and share an occurrence; for $c=(i,a,b)$, $c'=(j,a',b')$ with $|i-j|=1$, $S(c,c')=-1$ if $a<a'<b<b'$ and $+1$ if $a'<a<b'<b$ when $i<j$
(the signs exchanged when $i>j$); all other entries are $0$. We do not prove here that this is the symmetrized Seifert form of the fibre surface; it agrees with
R1 on every word we compared (Section~\ref{sec:search}; its sign constants were fixed by comparison with R1 on the words up to length~$10$, so on those words the agreement is a consistency check, on the longer words a test), and the certificate of Remark~\ref{rem:cert} is given for Sage's Seifert matrix as well. All three agree, with nullity $0$, and the three determinants agree. R2 and R3 are not independent of each other: for words in which every generator occurs, $V+V^{\mathsf T}=DPSP^{\mathsf T}D$ with $P$ the permutation that reorders the cycles $(i,a,b)$ of R3 by $a$, the position of the first of their two occurrences, and $D$ diagonal with sign $(-1)^{i+1}$ on the cycles of $\sigma_i$, checked exactly on K54 and on $190$ random positive words by a later, separate Claude Code reader (third reading round) and on K54 and $286$ further random positive words by us (\texttt{certificate/congruence\_check.py}); in Sage's order of the cycles, which is the order by $a$, this is the congruence by the signs $(-1)^{i}$ that browser-Claude reported on K54 and on the $555$ of $600$ random positive words that use every generator (its fifth-round archive in the deposit, \texttt{09\_congruence\_random\_sage.py}, without a log; the count is in that archive's README) (a global sign does not matter); this suggests that they are one form in two implementations, and we count them as one route. R1 is a different computation. Separately, a fresh reader (a separate Claude Code
agent, using the same software as R1 and R2) recomputed every row from Sage's Seifert matrix by two exact methods (characteristic polynomial with Descartes' rule, in the same code as R2, and symmetric
elimination over $\mathbb Q$, its own) and with SnapPy, and found the Alexander polynomial of degree span $b_1$ with leading coefficient $1$ in every row, consistent with
genus $b_1/2$. Hyperbolicity was certified with SnapPy's interval method \texttt{verify\_hyperbolicity}; whether a single call succeeds depends on the triangulation,
and for K58 and K73 the fresh reader's first certification call failed; its second run certified K58 at the default precision and K73 with $212$ bits, after a failure at the default precision. The volumes in the table are SnapPy's (rounded).
\end{proof}

\begin{corollary}\label{cor:fail}
The strict inequality $-\sigma>\tfrac12 b_1$ fails for positive braid knots on $5$ strands ($\gamma_4$, with equality) and on $6$ strands (E29, with
equality); the non-strict inequality $-\sigma\ge\tfrac12 b_1$ fails on $5$ strands (K54, K58, K88) and on $6$ strands (K47, K73). None of the seven
knots is the closure of a positive braid on at most four strands.
\end{corollary}

\begin{proof}
The first two statements are read off the table. Since $b_1$ and $\sigma$ depend only on the closure, a positive braid on $\le4$ strands with one
of these closures would satisfy $-\sigma>\tfrac12 b_1$ by~\cite[Theorem~1]{F2} (a positive braid on fewer strands can be stabilized positively to four
strands), which the table excludes.
\end{proof}

\begin{remark}[stabilisation]\label{rem:stab}
Appending a new strand with one positive letter (positive Markov stabilisation) keeps the closure and raises $l$ and $b$ by one, so $b_1$ and $\sigma$ are
unchanged. Hence, as a statement about braids, both the strict and the non-strict inequality fail on every strand number $b\ge5$; the knots are the same.
We determine neither the braid index nor the crossing number of the seven knots.
\end{remark}

\begin{remark}[connected sums]\label{rem:sum}
If $\beta_1\in B_{a}$ and $\beta_2\in B_{c}$ are positive, the word $\beta_1\cdot\beta_2[+(a-1)]$ on $a+c-1$ strands ($\beta_2[+s]$: every index raised by
$s$; the two parts share one strand) is positive and closes to the connected sum of the two closures. As $\sigma$~\cite[Lemma~2]{F1} and
$b_1=l-b+1$ are additive under this operation, the $m$-fold connected sum $\mathrm{K54}^{\#m}$, the closure of a positive braid on $4m+1$ strands,
has excess $-m$: positive braid knots lie arbitrarily far below the line. For $m\ge2$ these knots are composite; $-\sigma/b_1=24/50$ for every $m$, and this follows
from additivity. We checked $m=2$ ($9$ strands, length $108$, $b_1=100$, $-\sigma=48$) and $m=3$ ($13$ strands, length $162$, $b_1=150$,
$-\sigma=72$) by the three computations of Proposition~\ref{prop:rows}.

Powers stay on five strands (pointed out by browser-Claude in a reading round of this note). For $k$ prime to $5$ the permutation of $\mathrm{K54}^k$ is a $5$-cycle, so its closure is a knot with $b_1=54k-4$; with the bound
(L) of Section~\ref{sec:H} and $-\st(\mathrm{K54})\le184/7$ one gets $-\sigma(\mathrm{K54}^k)\le 184k/7+4$, so the excess is at most $6-5k/7$, which tends to
$-\infty$. Exactly, the excess is $-2,-3,-4,-6,-7$ for $k=2,3,4,6,7$ (signatures in Section~\ref{sec:H}). For $k=2$ the complement is hyperbolic (verified with interval arithmetic, volume $98.3144$), so $\mathrm{K54}^2$ is prime.
We have not shown that these knots are prime for every $k$.
\end{remark}

\begin{remark}[an integer certificate for K54]\label{rem:cert}
Let $S$ be the form ($50\times50$, diagonal $-2$) given for K54 by the rule of Proposition~\ref{prop:rows}. The deposit contains $13$ integer vectors
$v_1,\dots,v_{13}\in\mathbb Z^{50}$ with $v_i^{T}Sv_j=0$ for $i\ne j$ and $v_i^{T}Sv_i>0$ (largest entry $626$ in absolute value). Hence $S$ is positive
definite on a $13$-dimensional subspace, $\sigma\ge 13-37=-24$, and $-\sigma(\mathrm{K54})\le 24<25=b_1/2$. Checking it needs integer arithmetic only:
\texttt{certificate/verify\_certificate.py} rebuilds $S$ from the word by the rule of Proposition~\ref{prop:rows} and evaluates the $91$ products. Because
that rule is our own, the deposit also contains $13$ vectors for $V+V^{\mathsf T}$, with $V$ the Seifert matrix of the closure computed by Sage (its
\texttt{Link.seifert\_matrix}, documented as the algorithm of Section~3.3 of~\cite{Col}); largest entry $162$; checked with integer arithmetic by
\texttt{certificate/verify\_certificate\_sage.py} on $V$ as stored in the deposit (computed with Sage by \texttt{certificate/k54\_certificate\_sage\_seifert.py}).
\end{remark}

\section{The homogenized form}\label{sec:H}

We write (H) for the homogenized inequality $-\st(\beta)\ge\tfrac12 l(\beta)$.

Feller~\cite[p.~4, paragraph after Lemma~1]{F1}: ``for every $\beta$ in $B_b$, we have $|\sigma(\beta)-\st(\beta)|\le b-1$, which follows from $\sigma$
being a quasi-morphism of defect $b-1$.'' (L) Since $\st(\beta^k)=k\,\st(\beta)$, applying this to $\beta^k$ gives
\[
\frac{-\sigma(\beta^k)-(b-1)}{k}\;\le\;-\st(\beta)\;\le\;\frac{-\sigma(\beta^k)+(b-1)}{k}\qquad(k\ge1).
\]

\emph{Exact values.} The fresh reader computed $-\sigma(\mathrm{K54}^k)$ exactly by the three computations of its check (two exact evaluations of Sage's Seifert form and SnapPy), with nullity $0$:
\[
-\sigma(\mathrm{K54}^k)=24,\ 50,\ 76,\ 102,\ 128,\ 154,\ 180\qquad(k=1,\dots,7),
\]
where for $k=5$ the closure is a 5-component link, and, by the same three computations, $-\sigma(\mathrm{K73}^k)=32,\ 164,\ 230$ for $k=1,5,7$. For K54 ($b=5$, $l=54$), $k=4$ gives $-\st\le106/4=26.5<27=\tfrac12 l$, and $k=7$ gives
$-\st(\mathrm{K54})\in[176/7,\,184/7]\approx[25.14,\,26.29]$; with any defect constant $C<9$ in place of $b-1=4$ the same argument would still give $-\st<\tfrac12 l$. For K73
($b=6$, $l=73$), $k=7$ gives $-\st\le235/7\approx33.57<36.5$.

\begin{proposition}\label{prop:H}
The homogenized inequality $-\st(\beta)\ge\tfrac12 l(\beta)$ fails for the positive $5$-braid K54 and the positive $6$-braid K73.
\end{proposition}

This rests on the exact signatures above and on the defect bound (L) from~\cite{F1}.

\emph{SnapPy values.} With SnapPy signatures of $\beta^k$ for $k$ in $4,8,12,16,24$ (the script stops after the first power that took more than $900$\,s, and our logs record only the best $k$; for E29, K73 and K88 the best bound is at $k=16$, and the logs do not show whether $k=24$ was reached for them), the best upper bounds for $-\st$ from (L) over the powers computed are:
\begin{center}\small
\begin{tabular}{@{}lccccccc@{}}
\toprule
 & $\gamma_4$ & E29 & K47 & K54 & K58 & K73 & K88 \\
\midrule
bound for $-\st$ & 17.9167 & 14.3750 & 21.4167 & 25.5833 & 27.5833 & 33.2500 & 42.1250 \\
at $k=$ & 24 & 16 & 24 & 24 & 24 & 16 & 16 \\
$\tfrac12 l$ & 18 & 14.5 & 23.5 & 27 & 29 & 36.5 & 44 \\
\bottomrule
\end{tabular}
\end{center}
so, with these signatures, (H) fails for all seven words. SnapPy also gives $-\sigma(\mathrm{K54}^k)=128,154,180,202$ for $k=5,\dots,8$ (the first three
equal to the exact values) and $306,406,610,814$ for $k=12,16,24,32$; with $k=32$ the bound for K54 is $(814+4)/32=25.5625$. In the fifth reading round of this note,
browser-Claude recomputed exactly the signatures behind the seven entries of the table above (for K54 the entry at $k=24$) and $-\sigma(\mathrm{K54}^{32})=814$, and found the same signatures as SnapPy (characteristic polynomial; its log \texttt{exact\_powers.log} is in the deposit~\cite{Z}). By the exact values above, $-\sigma(\mathrm{K54}^k)=26k-2$ for $k\le7$, while SnapPy gives $202$, not $206$, at $k=8$. Apart from these exact values the
higher-power signatures are SnapPy values; they are not the three-computation values above. We do not determine $\st(\mathrm{K54})$ and claim no slope.

\section{Searches}\label{sec:search}

\emph{Exhaustive search on five strands.} A positive $5$-braid word that closes to a knot has even length (its permutation is a $5$-cycle). Words in
which some generator is missing close to split links; words in which some $\sigma_i$ occurs exactly once close, after conjugation and commutation, to
$\sigma_iXY$ with $X$ in $\sigma_1,\dots,\sigma_{i-1}$ and $Y$ in $\sigma_{i+1},\dots,\sigma_4$, i.e.\ to a connected sum of positive braid closures on at most
four strands; as $\sigma$~\cite[Lemma~2]{F1} and $b_1=l-b+1$ are additive here, such words close to the unknot or lie strictly above the line by~\cite[Theorem~1]{F2}
(after positive stabilisation of each summand to four strands). The search therefore
takes every word in which each generator occurs at least twice: one word per class under cyclic rotation at lengths $8$--$12$; at lengths $14$--$22$ a
filter in addition drops a word when moving one letter later past letters that commute with it (a commutation of distant generators) turns it into a word of smaller code. Here a word is coded as an integer in base $4$, the letter $\sigma_i$ as the digit $i-1$, with the last letter as the most significant digit, and ``smaller'' refers to this code. The filtered list is not one word per class (at length
$14$ there are $28{,}336$ classes under rotation and commutation, against the $148{,}177$ words listed below; count by browser-Claude in a reading round of this note; the README of its fifth-round archive in the deposit reports the same count).
Every word that passes has the smallest code among its rotations. The filter keeps a word of every class under rotation and commutation: the word of smallest code in such a class is minimal under rotation, and no commutation makes it smaller, so it is not dropped; words of one class are the same braid up to conjugation, so they have the same closure and signature. Lengths $8$, $10$, $12$: $38$, $4{,}170$, $149{,}978$ words, SnapPy signatures, minimum $|\sigma|=4,6,6$ for
$g=b_1/2=2,3,4$. Lengths $14$--$22$, GPU, signature of the canonical-surface form (R3) from floating-point eigenvalues:
\begin{center}
\begin{tabular}{@{}lrrrrr@{}}
\toprule
length & 14 & 16 & 18 & 20 & 22 \\
\midrule
words & 148{,}177 & 1{,}668{,}139 & 17{,}015{,}619 & 164{,}001{,}589 & 1{,}525{,}793{,}330 \\
$g$ & 5 & 6 & 7 & 8 & 9 \\
min $|\sigma|$ & 6 & 8 & 8 & 8 & 10 \\
words with $|\sigma|\le g$ & 0 & 0 & 0 & 6 & 0 \\
\bottomrule
\end{tabular}
\end{center}
The smallest absolute eigenvalue met at length $22$ was $7.1\cdot10^{-5}$; no word was flagged below the threshold $10^{-6}$. The form (R3) agrees with
SnapPy on all $154{,}158$ words stored by that run at lengths $8$--$12$ (at length $12$ it stored $149{,}950$ of the $149{,}978$ classes; why $28$ are missing
was not traced; the README of browser-Claude's fifth-round archive in the deposit reports a run over all $149{,}978$, with the same minimum; that archive holds the scripts, and its search log covers only lengths $18$ and $20$); lengths $14$--$18$ were also run without the commutation reduction ($1{,}067{,}586{,}904$ words at
length $18$), with the same minima and no word with $|\sigma|\le g$. The six words of length $20$ have exact signature $-8$ (SnapPy and Sage), and their complements are hyperbolic (verified); the six words lie in one class under rotation and commutation of distant generators (browser-Claude's \texttt{04\_length20\_class.py} in its fifth-round archive in the deposit, without a log), so they close to one
knot; the class contains \w{34233423342312231221}, with $b_1=16$, $\det 1$, volume $13.3555$. It lies on the line on five strands and is shorter than
$\gamma_4$; it was found by our search, and we gave it to browser-Claude as $\beta$ in the outside reading round of 12 November 2026 in which it found the seven words (its archive lists it under that name). So the search found no positive
$5$-braid word of length $\le22$ that closes to a knot below the line. The search uses floating-point eigenvalues of exact integer matrices and is a computer search,
not a proof.

\emph{Determinant $1$ at length $24$.} If $\det=1$, then $V+V^{\mathsf T}$ is even unimodular and $\sigma\equiv0\pmod 8$. Over the same filtered words, determinants
were computed modulo two primes near $2^{31}$ from the reduced Burau matrix at $t=-1$, and signatures for the words with determinant $\pm1$ modulo
both primes (this includes every word of determinant $1$). Length $22$: $36{,}872{,}263$ such words, all with $|\sigma|=16>g=9$. Length $24$:
$13{,}869{,}870{,}793$ filtered words, $1{,}019{,}051{,}489$ of them with determinant $\pm1$ modulo both primes, all with $|\sigma|=16>g=10$. So at length $24$ nothing on or below the line has
determinant $1$; other determinants at length $24$ were not searched.

\emph{Control on four strands.} Where Feller's theorem applies, the same machinery must find nothing: positive $4$-braid knots of odd length
$5$--$21$ (at length $5$ no word uses every generator at least twice; GPU, the same filter, $28{,}019{,}681$ words at length $21$, minimum $|\sigma|=10$, $g=9$) and $5$--$15$ (SnapPy, rotation classes, $429{,}928$ at length $15$)
give $0$ cases with $|\sigma|\le g$, and the two routes have the same minimum at every common length from $7$ to $15$. As a check of the GPU path itself, it reproduces $\sigma=-8$ on the six five-strand
equality words of length $20$.

\emph{Shortening (heuristic).} From browser-Claude's below-line words of length at most $70$ ($1{,}805$ words of lengths $54$--$70$ on five strands,
$834$ of lengths $47$--$67$ on six; $2{,}639$ in all, $2{,}637$ of them distinct up to cyclic rotation, all used as seeds), we removed every pair of letters and kept the children that are
knots using all generators: $1{,}431{,}868$ children. None lies below the line, so no child was shortened further; at every length the smallest excess among the
children is $0$. The longer words K73 and K88 were not seeds; in a reading round browser-Claude reported (in its reply; its script \texttt{05\_children.py} is in its fifth-round archive in the deposit, without a log) that removing one pair of letters from each gives
knots of lengths $71$ and $86$ below the line, shorter than these two but longer than K54. This proves nothing about minimality; the shortest known below-line words have
length $54$ (five strands) and $47$ (six strands).

\section{What is not claimed, and how the words were found}

We do not claim the exact value of $\st(\mathrm{K54})$, any slope, minimality of the words, the braid index or the crossing number of the knots, or
that the examples are the first of their kind. Our literature search (the sources above, the theses of Feller and Liechti, arXiv, citing works of~\cite{F1,F2,GL} in OpenAlex and of~\cite{F1,GL} in Semantic Scholar, Google Scholar, MathOverflow) found no published counterexample. Baader, Lewark and Liechti~\cite[Section~7]{BLL} enumerated positive braid knots by computer (on up to $2g$ strands) and show all positive braid knots of
genus at most $5$ (Figure~12, as checkerboard graphs, without signatures); they also announce a list of the prime ones of genus at most $6$ on the second author's
homepage, in agreement with a list of Stoimenow; we have seen neither list. We are not aware of
a published example of this kind and would be glad to learn of one.

The seven words were found by browser-Claude (Claude in a web browser, model Claude Fable~5.2, Anthropic) during an outside reading round of our
project, by heuristic searches of its own (random walks and simulated annealing over positive words, and for $\gamma_4$ a two-parameter family of words, with floating-point signatures); its archive, with its
scripts, $1{,}752$ equality words and $11{,}355$ below-line words, is reproduced unchanged in the deposit. We verified the seven words as described above;
the exhaustive search, the control run and the shortening search are ours.

\subsection*{Tool use}
This work was prepared with substantial use of AI systems, working together with the author.
\begin{itemize}[leftmargin=1.4em]
\item \emph{Discovery of the words.} Claude in a web browser (Claude Fable~5.2, Anthropic), in an outside reading round; its own code ran in its
browser session.
\item \emph{Mathematics, code and runs.} Claude Code (Anthropic) under the author's direction: the verification, the searches (Python with SnapPy~\cite{SP} and
Sage~\cite{Sage}; the GPU searches as CUDA kernels through CuPy), the literature search (arXiv API, OpenAlex, Semantic Scholar, web search; the author by
hand on Google Scholar and MathOverflow).
\item \emph{Writing and typesetting.} The text and the \LaTeX{} source were written by Claude Code, in English.
\item \emph{Checking.} The statements were read, before this note was written, by a separate Claude Code agent in an independent cold read (with its
own computations) and by outside AI readers (Claude in a web browser and DeepSeek); the note itself was read in the same way (a separate Claude Code agent,
browser-Claude --- the same model that found the words --- and DeepSeek). Contributions from these rounds that entered the text: browser-Claude pointed
out the family of powers of K54, counted the classes under rotation and commutation, reported shorter below-line children of K73 and K88, found that the
forms of R2 and R3 are congruent, showed that the six length-$20$ words lie in one class, and recomputed exactly the signatures of the powers used in the table of Section~\ref{sec:H}; DeepSeek
and the separate Claude Code readers found that the rule for $S$ was missing; the Claude Code readers proved that the search filter keeps a word of every
class and showed the one-class property as well. In these rounds every reader except DeepSeek is an instance of Claude, and no human has redone
the computations. Findings were checked and incorporated where they held. Version~2 follows a reading of the published version~1 together with its deposit by a separate Claude Code agent (all files) and by Claude in a web browser and Le~Chat (Mistral~AI) (the texts of the deposit files except the licences and browser-Claude's two archives, the data in excerpts); it corrects statements about the computations and the deposit; no result changes.
\end{itemize}
The author takes full responsibility for all contents.

\subsection*{Data and code}
The words (plain text and JSON), the scripts and logs of the three signature computations, of the powers and of the homogenized bounds, the search scripts with
their result files and logs (apart from some working records, among them the state of the script of the filtered run at length $18$; see the README), and browser-Claude's original archive are in the deposit~\cite{Z} on Zenodo; the deposit's README describes which file supports which
statement of our own computations. Results of the outside readers are attributed to them in the text; the deposit contains browser-Claude's
archives of 12 November and of the fifth reading round of this note, and the scripts of the fresh Claude Code reader of Proposition~\ref{prop:rows}, but not
the scripts of the Claude Code reader of the third reading round (its $190$ random words).

\end{document}